\documentclass[11pt]{article}

\usepackage{authblk}
\usepackage{currfile}
\usepackage{floatrow}
\usepackage{amsmath,amsthm,verbatim,amssymb,amsfonts,amscd}

\usepackage{xcolor}
\usepackage{graphicx,tikz,caption,subfig}
\usepackage{mathrsfs}
\usepackage{bm}
\usepackage{float}

\usepackage{setspace}
\usetikzlibrary{arrows,shapes,positioning}
\usetikzlibrary{decorations.markings}
\tikzset{negative edge/.style={line width=.9pt,dash pattern=on 2.8pt off 1.8pt}}
\tikzstyle arrowstyle=[scale=1]
\tikzstyle directed=[postaction={decorate,decoration={markings, mark=at position 0.65 with {\arrow[arrowstyle]{stealth}}}}]
\tikzstyle redirected=[postaction={decorate,decoration={markings, mark=at position 0.5 with {\arrow[arrowstyle]{stealth}}}}]

\usepackage[shortlabels]{enumitem}
\newtheorem{theorem}{Theorem}[section]

\newtheorem{definition}[theorem]{Definition}
\newtheorem{conjecture}[theorem]{Conjecture}

\newtheorem{lemma}[theorem]{Lemma}

\newtheorem{claim}{Claim}

\DeclareMathOperator{\supp}{{\rm supp}}

\newcommand{\Z}{\mathbb{Z}}

\newcommand{\JCTB}{{\it J. Combin. Theory Ser. B}}

\newcommand{\JGT}{{\it J. Graph Theory}}

\newcommand{\DM}{{\it Discrete Math.}}

\newcommand{\SIAMDM}{{\it SIAM J. Discrete Math.}}

\newcommand{\AnDM}{{\it Ann. Discrete Math.}}

\begin{document}

\title{Nowhere-zero $3$-flows in $6$-edge-connected signed graphs}

\author{
You Lu\thanks{School of Mathematics and Statistics, Northwestern Polytechnical University, Xi'an, Shaanxi 710129, China. Email: luyou@nwpu.edu.cn. Partially supported by National Natural Science Foundation of China (Nos. 12431013, 12671418).},
~~Zhenyu Tian\thanks{School of Mathematics and Statistics, Northwestern Polytechnical University, Xi'an, Shaanxi 710129, China. Email: tianzhenyu@mail.nwpu.edu.cn.},
~~Yezhou Wu\thanks{Ocean College, Zhejiang University, Zhoushan, Zhejiang 316021, China. Email: yezhouwu@zju.edu.cn.}
}

\date{}
\maketitle

\begin{abstract}
Wu et al. [\emph{SIAM Journal on Discrete Mathematics}, 
28 (2014), 1628--1637] conjectured that every $5$-edge-connected 
flow-admissible signed graph admits a nowhere-zero $3$-flow. 
Tutte's $3$-flow conjecture follows as a special case by taking 
all edges to be positive. Wu et al. confirmed their conjecture 
for $8$-edge-connected signed graphs. In this paper, we lower 
this bound from $8$ to $6$ by proving that every $6$-edge-connected 
flow-admissible signed graph admits a nowhere-zero $3$-flow.

\end{abstract}

\section{Introduction}
We write $k$-NZF for a nowhere-zero $k$-flow. By planar duality,
Gr\"otzsch's $3$-color theorem implies that every $4$-edge-connected
plane graph admits a $3$-NZF (see~\cite{ltwz}). Tutte proposed
the following extension to ordinary graphs.

\begin{conjecture}[$3$-flow conjecture, see {\cite[Problem~48]{bondy}}]\label{conj:tutte}
Every $4$-edge-connected ordinary graph admits a $3$-NZF.
\end{conjecture}

Thomassen~\cite{thomassen} proved Conjecture~\ref{conj:tutte} for
$8$-edge-connected graphs. Lov\'asz et al. lowered the bound to $6$.

\begin{theorem}[\cite{ltwz}]\label{thm:ordinary}
Every $6$-edge-connected ordinary graph admits a $3$-NZF.
\end{theorem}

A signed graph is \emph{flow-admissible} if it admits a $k$-NZF for
some positive integer $k$. Consider the signed graph obtained from a
triangle by replacing each edge with two parallel edges of opposite
signs. Wu et al.~\cite{wu} observed that this signed graph is
$4$-edge-connected and admits a $4$-NZF but has no $3$-NZF.
Thus the edge-connectivity bound in the following conjecture
would be sharp.

\begin{conjecture}[\cite{wu}]\label{conj:signed}
Every $5$-edge-connected flow-admissible signed graph admits a $3$-NZF.
\end{conjecture}

Conjecture~\ref{conj:signed} implies Conjecture~\ref{conj:tutte}.
Indeed, by a result of Kochol~\cite{kochol}, it suffices to prove
Conjecture~\ref{conj:tutte} for $5$-edge-connected ordinary graphs.
Every such graph is flow-admissible when all its edges are positive.

Wang et al.~\cite{wlm2026} verified Conjecture~\ref{conj:signed}
when the underlying graph has independence number at most two.
For general signed graphs, the following bounds are known.

\begin{theorem}[\cite{zhu}]\label{thm:eleven}
Every $11$-edge-connected flow-admissible signed graph admits a $3$-NZF.
\end{theorem}

\begin{theorem}[\cite{wu}]\label{thm:eight}
Every $8$-edge-connected flow-admissible signed graph admits a $3$-NZF.
\end{theorem}

We lower the edge-connectivity bound in Theorem~\ref{thm:eight}
from $8$ to $6$.

\begin{theorem}\label{thm:six}
Every $6$-edge-connected flow-admissible signed graph admits a $3$-NZF.
\end{theorem}

Section~\ref{sec:preliminaries} introduces our notation and gives
several lemmas on flows, lifting edges and extending preorientations.
In Section~\ref{sec:main-proof}, we prove Theorem~\ref{thm:six}.

%%%%%%%%%%%%%%%%%%%%%%%%%%%%%%%%%%%%%%%%%
\section{Notation and lemmas}\label{sec:preliminaries}

All graphs are finite and may have loops and parallel edges.
A \emph{signed graph} $(G,\sigma)$ consists of a graph $G$ and a
\emph{signature} $\sigma:E(G)\to\{1,-1\}$. An edge $e$ is
\emph{positive} if $\sigma(e)=1$ and \emph{negative} if $\sigma(e)=-1$.
When the signature is clear, we write $G$ for $(G,\sigma)$.
We write $\sigma_G$ when we need to specify the graph.
Let $G^+$ and $G^-$ denote the spanning subgraphs of $G$ formed by
its positive and negative edges, respectively. We regard an ordinary
graph as a signed graph in which all edges are positive.

For $X\subseteq V(G)$, let $G[X]$ be the subgraph induced by $X$
and put $\bar X=V(G)\setminus X$. For disjoint sets
$X,Y\subseteq V(G)$, let $E_G(X,Y)$ be the set of edges joining
$X$ and $Y$. We write $E_G(x,Y)$ when $X=\{x\}$. Put
$\delta_G(X)=E_G(X,\bar X)$ and $d_G(X)=|\delta_G(X)|$.
For a vertex $x$, $\delta_G(x)=\delta_G(\{x\})$ consists of the
non-loop edges incident with $x$, while its degree $d_G(x)$ counts
each incident loop twice. The \emph{local edge-connectivity}
between distinct vertices $x$ and $y$ is
$$
 \lambda_G(x,y)=\min\{d_G(X):y\in X\subseteq V(G)\setminus\{x\}\}.
$$
A graph is \emph{$k$-edge-connected} if $\lambda_G(x,y)\ge k$ for
all distinct $x,y\in V(G)$.

\emph{Switching} at $X\subseteq V(G)$ reverses the signs of precisely the
edges in $\delta_G(X)$. Two signed graphs are \emph{equivalent} if one
can be obtained from the other by a sequence of switchings. The
\emph{negativeness} $\epsilon(G)$ is the minimum number of negative
edges among all signed graphs equivalent to $G$. If
$|E(G^-)|=\epsilon(G)$, no switching decreases this number, so
\begin{equation}\label{eq:min-signature}
 d_{G^-}(X)\le d_{G^+}(X) \quad \mbox{for any } X\subseteq V(G).
\end{equation}

To \emph{contract} an edge $e$, identify its ends. Delete $e$ if
it is positive and retain it as a loop if it is negative.
For $S\subseteq E(G)$, let $G/S$ denote the graph obtained by
contracting all edges in $S$. For a subgraph $H$ of $G$, write
$G/H=G/E(H)$. Observe that $\epsilon(H)\le\epsilon(G)\le\epsilon(G/H)$.

%%%%%%%%%%%%%%%%%%%%%%%%%%%%%%%%%%%%%%%
\subsection{Flows and $\Z_3$-connectivity}

Following Bouchet~\cite{bouchet}, we regard each edge as having two
half-edges, one at each end. For a non-loop edge $e=uv$, write
$h_e^u$ and $h_e^v$ for its half-edges at $u$ and $v$. A loop has two
distinct half-edges at the same vertex. Let $H(G)$ be the set of all
half-edges, $H_G(v)$ the set of those incident with $v$, and $e_h$ the
edge containing $h$.

An \emph{orientation} of $G$ is a function $\tau:H(G)\to\{1,-1\}$
such that $\tau(h_1)\tau(h_2)=-\sigma_G(e)$ for the two half-edges
$h_1,h_2$ of each edge $e$. A half-edge $h$ at $v$ is directed
away from $v$ if $\tau(h)=1$ and toward $v$ if $\tau(h)=-1$.
For a negative edge $e$, the two half-edges have the same value,
which we denote by $\tau(e)$. We call $(G,\tau)$ an \emph{oriented
signed graph}. Switching at $X$ reverses the directions of the
half-edges incident with the vertices of $X$.

\begin{definition}\label{def:flow}
Let $(G,\tau)$ be an oriented signed graph, let $\Gamma$ be an
abelian group, and let $f:E(G)\to\Gamma$.
The \emph{boundary} of $f$ under $\tau$ is
the function $\partial(\tau,f):V(G)\to\Gamma$ given by
$$
\partial(\tau,f)(v)=\sum_{h\in H_G(v)}\tau(h)f(e_h) \quad \mbox{for each } v\in V(G).
$$
We write $\partial_G(\tau,f)$ when we need to specify the graph.
For a partial orientation, the sum is over the oriented half-edges
at $v$.

The pair $(\tau,f)$ is a \emph{$\Gamma$-flow} if $\partial(\tau,f)=0$.
When $\tau$ is understood, we write $f$ for $(\tau,f)$.
For a positive integer $k$, a \emph{$k$-flow} is a $\Z$-flow $f$
such that $|f(e)|<k$ for every $e\in E(G)$.
\end{definition}

The \emph{support} of $f$ is $\supp(f)=\{e\in E(G):f(e)\ne0\}$.
A flow $f$ is \emph{nowhere-zero} if $\supp(f)=E(G)$. We write
$\Gamma$-NZF and $k$-NZF for a nowhere-zero $\Gamma$-flow and a nowhere-zero
$k$-flow, respectively. The existence of either is independent of
the orientation and is preserved under switching.

\begin{lemma}[\cite{bouchet}]\label{lem:bouchet}
Let $G$ be a $2$-edge-connected signed graph. Then $G$ is
flow-admissible if and only if $\epsilon(G)\ne1$.
\end{lemma}

We write $\Z_3=\{0,1,-1\}$ for the additive group of integers modulo
three.

\begin{lemma}[\cite{xu}]\label{le: z3 to 3}
Let $G$ be a $2$-edge-connected signed graph. Then $G$ admits a
$3$-NZF if and only if it admits a $\Z_3$-NZF.
\end{lemma}

Let $\beta:V(G)\to\Z_3$. An orientation $\tau$ of $G$
\emph{realizes} $\beta$ if $\partial_G(\tau,1)=\beta$, where $1$
denotes the constant function $e\mapsto1$. We say that $G$
\emph{realizes} $\beta$ if it has such an orientation.
Since reversing an edge and negating its value preserves the
boundary, every $\Z_3$-NZF gives an orientation realizing the zero
function. Conversely, any such orientation $\tau$ gives a $\Z_3$-NZF
$(\tau,1)$.

A function $\beta:V(G)\to\Z_3$ is \emph{zero-sum} if
$\sum_{v\in V(G)}\beta(v)=0$.

\begin{definition}\label{def:connectivity}
A signed graph $G$ is \emph{$\Z_3$-connected} if one of the
following holds.
\begin{enumerate}[\rm (i),nosep]
\item {\rm (\cite{JLPT1992}, \cite{llmz2018})} $\epsilon(G)=0$ and
the all-positive signed graph equivalent to $G$ realizes every
zero-sum function $\beta:V(G)\to\Z_3$.
\item {\rm (\cite{llmz2018})} $\epsilon(G)\ge2$ and $G$ realizes
every function $\beta:V(G)\to\Z_3$.
\end{enumerate}
\end{definition}

\begin{lemma}[\cite{llmz2018}]\label{lem:A-conn}
Let $G$ be a signed graph with $\epsilon(G)\ge2$, and let $H$ be a
connected subgraph of $G$. Suppose that $H$ is $\Z_3$-connected and
that either $E(H^-)=\emptyset$ or $\epsilon(H)\ge2$. Then $G$ admits
a $\Z_3$-NZF if and only if $G/H$ admits one.
\end{lemma}

\begin{lemma}[\cite{llmz2018}]\label{lem: small negativeness}
Every $6$-edge-connected signed graph $G$ with
$\epsilon(G)\in\{0,2,3\}$ is $\Z_3$-connected.
\end{lemma}

%%%%%%%%%%%%%%%%%%%%%%%%%%%%%%%%%%%
\subsection{Lifting edges}

Let $e_1=uv_1$ and $e_2=uv_2$ be distinct edges. To \emph{lift}
them at $u$, replace them by an edge $v_1v_2$ whose sign is the
product of their signs. The vertices $u,v_1,v_2$ need not be
distinct. Write $G_{[e_1,e_2]}$ for the resulting signed graph.
Every $3$-NZF or $\Z_3$-NZF in $G_{[e_1,e_2]}$ extends to one in
$G$, with opposite contributions from the two paired half-edges at $u$.

\begin{lemma}[\cite{wu}]\label{le:negativeness}
Let $e_1$ and $e_2$ be distinct edges incident with a vertex $u$
of a signed graph $G$. Then $\epsilon(G_{[e_1,e_2]})\ge\epsilon(G)-2$.
\end{lemma}

\begin{lemma}[\cite{mader}]\label{thm:mader}
Let $u$ be a vertex of a connected graph $G$ such that
$|\delta_G(u)|\ge4$ and no edge in $\delta_G(u)$ is a bridge.
Then there are distinct edges $uv_1,uv_2\in\delta_G(u)$ such that
$$
\lambda_{G_{[uv_1,uv_2]}}(x,y)=\lambda_G(x,y) \quad\text{for all distinct }x,y\in V(G)\setminus\{u\}.
$$
\end{lemma}

\begin{lemma}\label{lem:complete}
Let $G$ be a $6$-edge-connected signed graph with $|V(G)|\ge3$, and
let $u$ be a vertex of degree six incident with no loop. Then the
edges in $\delta_G(u)$ can be lifted in pairs so that deleting $u$
gives a $6$-edge-connected signed graph $K$ with
$\epsilon(K)\ge\epsilon(G)-2$.
\end{lemma}

\begin{proof}
By Lemma~\ref{thm:mader}, we may lift a pair at $u$ so that the
resulting graph $H$ satisfies $\lambda_H(x,y)\ge6$ for all distinct
$x,y\in V(H)\setminus\{u\}$. Since $|\delta_H(u)|=4$, a bridge
at $u$ would give $\lambda_H(x,y)=1$ for some such $x,y$, a
contradiction. We may therefore lift a second pair at $u$ by
Lemma~\ref{thm:mader}. Lift the two remaining edges at $u$ and
delete $u$ to obtain $K$. Then $\lambda_K(x,y)=\lambda_H(x,y)\ge6$
for all distinct $x,y\in V(K)$.

Choose $X\subseteq V(K)$ so that switching at $X$ leaves exactly
$\epsilon(K)$ negative edges in $K$. Make the same switch in $G$.
By switching at $u$ if necessary, we may assume that at most three
edges at $u$ are negative. Thus at most one pair consists of two
negative edges. Restoring such a pair adds two negative edges,
while restoring any other pair leaves their number unchanged.
Hence $\epsilon(G)\le\epsilon(K)+2$.
\end{proof}

%%%%%%%%%%%%%%%%%%%%%%%%%%%%%%%%%%%%%%%

\subsection{Extending preorientations}

Let $H$ be a connected loopless ordinary graph, let $z\in V(H)$,
and let $\beta:V(H)\to\Z_3$ be a zero-sum function. An orientation
$\tau$ of the edges in $\delta_H(z)$ is called a \emph{preorientation
at $z$}. We say that $\tau$ \emph{extends} in $H$ if some orientation
of $H$ realizing $\beta$ agrees with $\tau$ on $\delta_H(z)$. Let
\begin{equation}\label{eq:Y}
  Y=\{v\ne z:d_H(v)=4,\ \beta(v)\ne0\}
    \cup\{v\ne z:d_H(v)=5,\ \beta(v)=0\}.
\end{equation}

For a partition $\mathcal P$ of $V(H)$ with $\{z\}\in\mathcal P$,
form $H_{\mathcal P}$ by identifying the vertices of each part and
deleting the resulting loops. The parts need not induce connected
subgraphs. Let $p_P$ be the vertex corresponding to $P\in\mathcal P$.
We keep the preorientation $\tau$ at $z$ and assign
$\sum_{x\in P}\beta(x)$ to $p_P$. These values define a zero-sum
function on $V(H_{\mathcal P})$. If $P=\{v\}$, we write $v$ for $p_P$.

The following lemma is a consequence of Theorems~1.15 and~1.21 of~\cite{critical}.

\begin{lemma}\label{lem:critical}
Suppose that $|V(H)|\ge3$, $d_H(v)\ge4$ for every $v\ne z$, and
$Y=\emptyset$. Let $\tau$ be a preorientation at $z$ with
$\partial_H(\tau,1)(z)=\beta(z)$. If $\tau$ does not extend in $H$
but extends in every $H_{\mathcal P}$ with fewer vertices than $H$,
then the following hold.
\begin{enumerate}[\rm (i),nosep]
\item $d_H(v)\le d_H(z)-2$ for every $v\ne z$.
\item If $d_H(z)\ge7$ and $d_H(v)=d_H(z)-2$ for some $v\ne z$,
then every vertex in $V(H)\setminus\{z,v\}$ has degree four.
\end{enumerate}
\end{lemma}

\begin{lemma}\label{lem:extension}
Let $H$ be a connected loopless ordinary graph with a zero-sum
function $\beta:V(H)\to\Z_3$, and let $z\in V(H)$ with $d_H(z)\le5$.
Suppose that $d_H(v)\ge4$ for every $v\ne z$ and that $d_H(X)\ge6$
whenever $X\subsetneq V(H)\setminus\{z\}$ and $|X|\ge2$. Let $Y$
be as in~\eqref{eq:Y}, and suppose that one of the following holds.
\begin{enumerate}[\rm (i),nosep]
\item $d_H(z)+|Y|\le7$.
\item $d_H(z)=5$, $|Y|=3$, and some vertex of $Y$ has degree five in $H$.
\end{enumerate}
Then every preorientation $\tau$ at $z$ with
$\partial_H(\tau,1)(z)=\beta(z)$ extends in $H$.
\end{lemma}

\begin{proof}
Fix a preorientation $\tau$ at $z$ with $\partial_H(\tau,1)(z)=\beta(z)$.
For each $y\in Y$, add an edge $zy$. If $d_H(y)=4$, orient $zy$
so that it contributes $\beta(y)\ne0$ at $y$. Otherwise orient
$zy$ arbitrarily. Let $H'$ and $\tau'$ be the resulting
graph and preorientation, respectively. Put
$$
\beta'=\beta+\partial_{H'}(\tau',1)-\partial_H(\tau,1).
$$
The added edges contribute $\beta'-\beta$ to the boundary. Thus
$\beta'$ is zero-sum, and $\tau'$ extends in $H'$ if and only if
$\tau$ extends in $H$. Each $y\in Y$ now has degree at least five,
with $\beta'(y)=2\beta(y)\ne0$ if $d_{H'}(y)=5$.
Hence the set in~\eqref{eq:Y} is empty for $H'$ and $\beta'$.

Suppose that $\tau'$ does not extend in $H'$. Choose a partition
$\mathcal P$ of $V(H')$ with $\{z\}\in\mathcal P$ such that $\tau'$
does not extend in $K=H'_{\mathcal P}$ and $|\mathcal P|$ is as
small as possible (Fig.~\ref{fig:preorientation-extension}).
Then $|V(K)|\ge3$, since otherwise $\tau'$ would already realize
the prescribed zero-sum function.
%%%%%%%%%%%%%%%%%%%%%%%%%%%%%%%%%%%%%%%%%
\begin{figure}[H]
\scriptsize
\captionsetup[subfloat]{labelsep=none,format=plain,labelformat=empty}
\centering
\tikzstyle{vertex}=[draw,fill=black,minimum size=3pt,inner sep=0pt,shape=circle]
% The first two panels share the same copy of H.
\newcommand{\drawlocalH}{%
  \path (0,0) (5.10,4.10);
  \path (2.42,4.50) node[vertex] (z) {};
  \path (0.82,1.08) node[vertex,fill=white,minimum size=4pt] (y) {};
  \path (2.96,1.08) node[vertex] (a) {};
  \path (4.04,0.92) node[vertex] (b) {};
  \draw[line width=0.9pt,directed] (a) -- (z);
  \draw[line width=0.9pt,directed] (z) to[bend left=13] (b);
  \draw[line width=0.9pt] (y) -- (a) -- (b);
  \draw[line width=0.9pt] (y) to[bend right=24] (b);
  \draw[line width=0.9pt] (y) -- (0.24,0.34) (y) -- (0.69,0.09);
  \draw[line width=0.9pt] (a) -- (2.20,1.78) (b) -- (4.72,0.12);
  \node at (2.42,4.91) {$z$};
  \node at (0.44,1.12) {$y$};
}
\begin{minipage}[c]{0.32\textwidth}
\centering
\subfloat[$H$]{%
\begin{tikzpicture}[scale=0.7]
\drawlocalH
\end{tikzpicture}%
}
\end{minipage}\hfill
\begin{minipage}[c]{0.32\textwidth}
\centering
\subfloat[$H'$]{%
\begin{tikzpicture}[scale=0.7]
\draw[black!60,line width=0.6pt] (3.50,1.00) ellipse (0.88cm and 0.46cm);
\drawlocalH
\draw[line width=0.9pt,directed] (y) -- (z);
\node at (4.75,1.14) {$P$};
\end{tikzpicture}%
}
\end{minipage}\hfill
\begin{minipage}[c]{0.32\textwidth}
\centering
\subfloat[$K=H'_{\mathcal P}$]{%
\begin{tikzpicture}[scale=0.7]
\path (0,0) (5.10,4.10);
\path (2.42,4.50) node[vertex] (z) {};
\path (0.82,1.08) node[vertex,fill=white,minimum size=4pt] (y) {};
\path (3.50,1.00) node[vertex] (p) {};
\draw[line width=0.9pt,directed] (p) to[bend left=16] (z);
\draw[line width=0.9pt,directed] (z) to[bend left=16] (p);
\draw[line width=0.9pt,directed] (y) -- (z);
\draw[line width=0.9pt] (y) -- (p);
\draw[line width=0.9pt] (y) to[bend right=24] (p);
\draw[line width=0.9pt] (y) -- (0.24,0.34) (y) -- (0.69,0.09);
\draw[line width=0.9pt] (p) -- (2.60,1.72) (p) -- (4.60,0.12);
\node at (2.42,4.91) {$z$};
\node at (0.44,1.12) {$y$};
\node[above right] at (p) {$p_P$};
\end{tikzpicture}%
}
\end{minipage}
\caption{The added edge $yz$ contributes $1$ at $y$,
and the part $P$ becomes $p_P$ in $K$.}
\label{fig:preorientation-extension}
\end{figure}
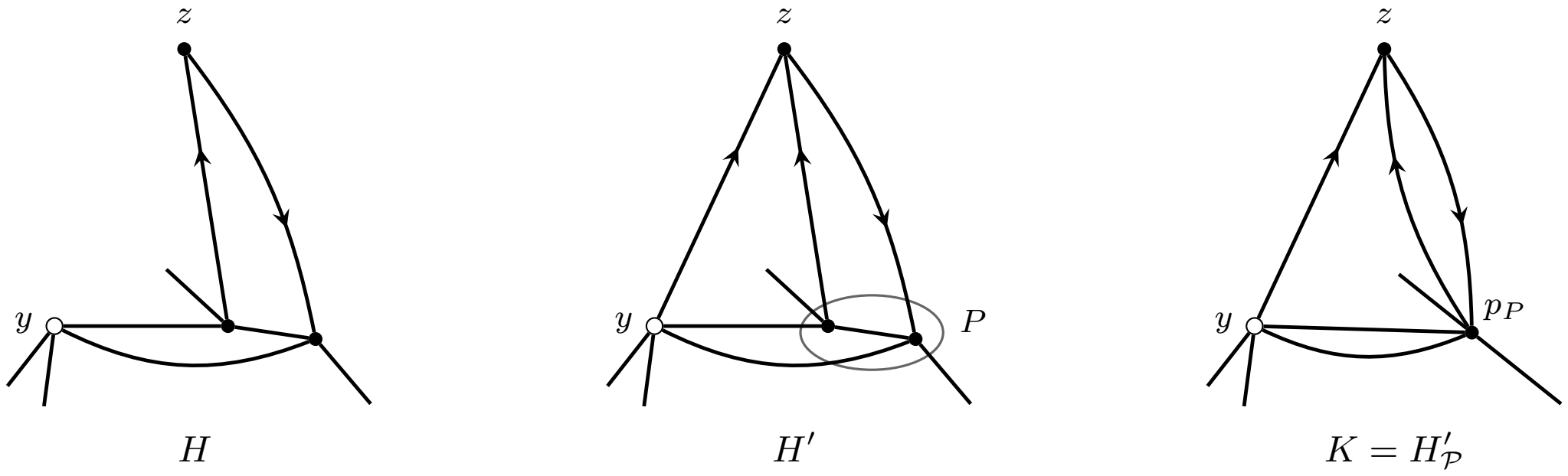
%%%%%%%%%%%%%%%%%%%%%%%%%%%%%%%%%%

Each part $P\in\mathcal P$ with $|P|\ge2$ is therefore a proper
subset of $V(H)\setminus\{z\}$, so
$$
 d_K(p_P)=d_{H'}(P)=d_H(P)+|P\cap Y|\ge6+|P\cap Y|.
$$
If $\{v\}\in\mathcal P$, then $v$ has the same degree and prescribed
value in $K$ as in $H'$. Thus $d_K(v)\ge4$ for every $v\ne z$,
and the set in~\eqref{eq:Y} is empty for $K$ as well.

By the choice of $\mathcal P$, $\tau'$ extends in every smaller
graph obtained from $K$ by identifying vertices other than $z$.
Since $d_K(z)=d_H(z)+|Y|\le8$, Lemma~\ref{lem:critical}\textup{(i)}
gives
$$
 4\le d_K(v)\le d_K(z)-2\le6
 \quad\text{for every }v\in V(K)\setminus\{z\}.
$$
In particular, $d_K(z)\ge6>d_H(z)$, so $Y\ne\emptyset$.
A part of size at least two meeting $Y$ would give a vertex of
degree at least seven in $K$. Hence $\{y\}\in\mathcal P$ and
$d_K(y)=d_H(y)+1\ge5$ for each $y\in Y$.

It follows that $d_K(z)\ge7$ and $|Y|=d_K(z)-d_H(z)\ge2$.
If $d_K(y)=d_K(z)-2$ for some $y\in Y$, then
Lemma~\ref{lem:critical}\textup{(ii)} gives $d_K(y')=4$ for every
$y'\in Y\setminus\{y\}$, a contradiction. Hence
$$
 5\le d_K(y)\le d_K(z)-3\le5 \quad \mbox{for each } y\in Y.
$$
It follows that $d_H(z)+|Y|=8$ and $d_H(y)=4$ for every $y\in Y$.
Neither \textup{(i)} nor \textup{(ii)} holds, a contradiction.
\end{proof}

%%%%%%%%%%%%%%%%%%%%%%%%%%%%%%%%%%%%%%%%%%%%%
\section{Proof of Theorem~\ref{thm:six}}\label{sec:main-proof}

Suppose to the contrary that $G$ is a counterexample to
Theorem~\ref{thm:six} with $|V(G)|+|E(G)|$ as small as possible.
By Lemma~\ref{le: z3 to 3}, it suffices to find a $\Z_3$-NZF in $G$.
Since $G$ is flow-admissible, $\epsilon(G)\ne1$ by
Lemma~\ref{lem:bouchet}. Thus $\epsilon(G)\ge4$ by
Lemma~\ref{lem: small negativeness}. Clearly, $|V(G)|\ge2$.

Every smaller $6$-edge-connected signed graph $K$ with
$\epsilon(K)\ge2$ is flow-admissible by Lemma~\ref{lem:bouchet}.
By the choice of $G$, each such $K$ admits a $3$-NZF and hence
a $\Z_3$-NZF.

\begin{claim}\label{cl:contract}
No connected subgraph of $G$ on at least two vertices is $\Z_3$-connected.
\end{claim}

\begin{proof}[Proof of Claim~\ref{cl:contract}]
Suppose that $J$ is such a subgraph. If $\epsilon(J)=0$, switch
in $G$ so that every edge of $J$ is positive. Otherwise
$\epsilon(J)\ge2$ by Definition~\ref{def:connectivity}.
The graph $G/J$ is smaller than $G$, remains $6$-edge-connected,
and satisfies $\epsilon(G/J)\ge\epsilon(G)$. By minimality, $G/J$
admits a $\Z_3$-NZF, which gives one in $G$ by
Lemma~\ref{lem:A-conn}, a contradiction.
\end{proof}
%%%%%%%%%%%%%%%%%%%%%%%%%%%%%%%%%%%%%%%%%%

A circuit of length two whose edges have the same sign is equivalent
to an all-positive one and hence is $\Z_3$-connected. By
Claim~\ref{cl:contract}, at most one edge of each sign joins any two
distinct vertices of $G$. Since $G$ is $6$-edge-connected,
$6\le|\delta_G(v)|\le2(|V(G)|-1)$ for every $v\in V(G)$.
Hence $|V(G)|\ge4$.

\begin{claim}\label{cl:regular}
$G$ is loopless and $7$-regular.
\end{claim}

\begin{proof}[Proof of Claim~\ref{cl:regular}]
Suppose that $G$ contains a loop $e$ at $v$. Delete $e$ if it is
positive and lift it with a non-loop edge at $v$ if it is negative.
The resulting graph $K$ is $6$-edge-connected. Deleting a positive
loop preserves negativeness, and a lifting decreases it by at most
two by Lemma~\ref{le:negativeness}. Thus $\epsilon(K)\ge\epsilon(G)-2\ge2$.
By minimality, $K$ admits a $\Z_3$-NZF, which extends to $G$,
a contradiction. Hence $G$ is loopless.

Suppose that $d_G(v)\ne7$ for some $v\in V(G)$. If $d_G(v)=6$,
apply Lemma~\ref{lem:complete} at $v$ to obtain $K$.
If $d_G(v)\ge8$, lift a pair at $v$ by Lemma~\ref{thm:mader}.
In this case the resulting graph $K$ is $6$-edge-connected since
$|\delta_K(v)|=d_G(v)-2\ge6$ and $\lambda_K(x,y)\ge6$ for all
distinct $x,y\ne v$. Moreover, $\epsilon(K)\ge\epsilon(G)-2$
by Lemma~\ref{le:negativeness}.

In both cases, $K$ is a smaller $6$-edge-connected signed graph
with $\epsilon(K)\ge2$. As above, a $\Z_3$-NZF in $K$ extends to
one in $G$, a contradiction. Hence $G$ is $7$-regular.
\end{proof}

%%%%%%%%%%%%%%%%%%%%%%%%%%%%%%%%%%%%%%%

By switching if necessary, we may assume that
$|E(G^-)|=\epsilon(G)$. Since parallel edges have opposite
signs and switching preserves this property, $G^+$ and $G^-$
are both simple.
By~\eqref{eq:min-signature}, $d_{G^+}(X)\ge d_G(X)/2\ge3$ for
every nonempty proper subset $X$ of $V(G)$. Thus $G^+$ is
$3$-edge-connected, and Claim~\ref{cl:regular} gives
\begin{equation}\label{eq:degrees7}
 d_{G^-}(v)\le3,\quad d_{G^+}(v)=7-d_{G^-}(v)\ge4
 \quad \mbox{for each } v\in V(G).
\end{equation}

To construct a $\Z_3$-NZF in $G$, we seek an orientation $\tau$
of $G^-$ and an orientation of $G^+$ realizing the function
\begin{equation}\label{eq:positive-boundary}
 \beta(v)=-\sum_{e\in\delta_{G^-}(v)}\tau(e)
 \quad\text{in }\Z_3 \mbox{ for each } v\in V(G).
\end{equation}
Two values in $\{1,-1\}$ sum to zero in $\Z_3$ exactly when they
differ, and three exactly when they agree. Thus, by
\eqref{eq:degrees7} and~\eqref{eq:positive-boundary}, a vertex
$v\ne z$ belongs to the set $Y$ in~\eqref{eq:Y} for $G^+$, $z$
and $\beta$ if and only if both values of $\tau(e)$ occur on
$\delta_{G^-}(v)$.

\begin{claim}\label{cl:cut}
There is a set $A\subsetneq V(G)$ with $|A|,|\bar A|\ge2$ and
$d_{G^+}(A)\le5$.
\end{claim}

\begin{proof}[Proof of Claim~\ref{cl:cut}]
Suppose that $d_{G^+}(X)\ge6$ whenever $|X|,|\bar X|\ge2$.
If $G^+$ also had minimum degree at least six, it would be
$6$-edge-connected and hence $\Z_3$-connected by
Lemma~\ref{lem: small negativeness}, contrary to
Claim~\ref{cl:contract}. By~\eqref{eq:degrees7}, some vertex $z$
therefore has $d_{G^+}(z)\in\{4,5\}$.

Choose distinct edges $e_1,e_2\in\delta_{G^-}(z)$ and set
$\tau(e)=1$ for every other negative edge $e$. Since
$\tau(e_1)+\tau(e_2)$ can take any value in $\Z_3$, we may orient
$e_1$ and $e_2$ so that
$$
 \sum_{v\in V(G)}\beta(v)=-2\sum_{e\in E(G^-)}\tau(e)=0
 \quad\text{in }\Z_3.
$$
Only the ends of $e_1$ and $e_2$ other than $z$ can belong to $Y$.
Hence $d_{G^+}(z)+|Y|\le5+2=7$. Choose a preorientation at $z$ in
$G^+$ with boundary $\beta(z)$. By
Lemma~\ref{lem:extension}\textup{(i)}, it extends to an orientation
of $G^+$ realizing $\beta$. Together with $\tau$, this gives a
$\Z_3$-NZF in $G$, a contradiction.
\end{proof}

Choose $A$ as in Claim~\ref{cl:cut} with $|A|$ as small as possible
among all signed graphs equivalent to $G$ having $\epsilon(G)$
negative edges. Denote the chosen graph again by $G$.
Since $G^+$ is simple with minimum degree at least four,
$d_{G^+}(X)\ge4|X|-2\binom{|X|}{2}\ge6$ when $|X|\in\{2,3\}$.
Thus $|A|\ge4$. Put $p=d_{G^+}(A)$ and $q=d_{G^-}(A)$.
By~\eqref{eq:min-signature} and $6$-edge-connectivity,
\begin{equation}\label{eq:cutbounds}
 1\le q\le p\le5,\qquad p+q\ge6.
\end{equation}
The minimality of $|A|$ also gives
\begin{equation}\label{eq:proper-A}
 d_{G^+}(X)\ge6 \quad\text{for every } X\subsetneq A \text{ with } |X|\ge2.
\end{equation}

\begin{claim}\label{cl:negativeB}
$\epsilon(G[\bar{A}])\ge2$.
\end{claim}

\begin{proof}[Proof of Claim~\ref{cl:negativeB}]
Suppose that $\epsilon(G[\bar A])\le1$. Switch at a subset of
$\bar A$ to obtain $G_1$ with
$|E(G_1^-[\bar A])|=\epsilon(G[\bar A])$. By switching at all of
$\bar A$ if necessary, we may also assume that
$d_{G_1^-}(A)\le(p+q)/2$. Since $G_1[A]=G[A]$ and
$|E(G^-)|\le|E(G_1^-)|$, we have
$$
 |E(G^-[\bar A])|+q\le\epsilon(G[\bar A])+(p+q)/2.
$$
Hence
\begin{equation}\label{eq:negative-ends}
 \sum_{x\in\bar A}d_{G^-}(x)
 =2|E(G^-[\bar A])|+q
 \le2\epsilon(G[\bar A])+p\le7.
\end{equation}

Since $d_{G^+}(\bar A)=p\le5$, we may choose $X\subseteq\bar A$
of minimum size with $|X|\ge2$ and $d_{G^+}(X)\le5$.
The $3$-edge-connectivity of $G^+$ implies that $G^+[X]$ is
connected. To contradict Claim~\ref{cl:contract}, it suffices
to show that $G^+[X]$ is $\Z_3$-connected.

Identify $\bar X$ to a vertex $w$ in $G^+$ and delete the resulting
loops to obtain $H$. Then $H-w=G^+[X]$, $d_H(w)\le5$ and
$d_H(x)=7-d_{G^-}(x)\ge4$ for every $x\in X$.
By the choice of $X$, $d_H(S)=d_{G^+}(S)\ge6$ for every
$S\subsetneq X$ with $|S|\ge2$.

Let $b:X\to\Z_3$ be any zero-sum function and set $b(w)=0$.
Fix a preorientation $\pi$ at $w$ and put $\beta=b+\partial_H(\pi,1)$.
Then $\beta$ is zero-sum and $\beta(w)=\partial_H(\pi,1)(w)$.
Any extension of $\pi$ realizing $\beta$ restricts to an orientation
of $G^+[X]$ realizing $b$.

Let $Y$ be as in~\eqref{eq:Y} for $H$, $w$ and $\beta$.
Since $Y\subseteq X\subseteq\bar A$,~\eqref{eq:negative-ends} gives
$$
 2|Y|+\bigl|\{y\in Y:d_H(y)=4\}\bigr|
 =\sum_{y\in Y}(7-d_H(y))=\sum_{y\in Y}d_{G^-}(y)\le7.
$$
Thus $|Y|\le3$, and if $|Y|=3$, at least two vertices of $Y$ have
degree five in $H$. Since $d_H(w)\le5$, Lemma~\ref{lem:extension}
gives the required extension of $\pi$.
\end{proof}

Let $Q$ be obtained from $G$ by identifying $A$ to a vertex $z$
and deleting the resulting loops. Then $Q$ is $6$-edge-connected,
and Claim~\ref{cl:negativeB} gives $\epsilon(Q)\ge\epsilon(G[\bar A])\ge2$.
Put $m=|E(G^-[A])|$.

\begin{claim}\label{cl:balanced-orientation}
Let $\tau$ be an orientation of $Q$ with boundary $m$ at $z$
and zero on $\bar A$ in $\Z_3$. Then
\begin{enumerate}[\rm (i),nosep]
\item At least $8-p$ edges $e\in\delta_{Q^-}(z)$ satisfy $\tau(e)=-1$.
\item If $m\equiv1\pmod3$, then $p=q=5$ and, in each of
$\delta_{Q^-}(z)$ and $\delta_{Q^+}(z)$, three or four edges $e$
satisfy $\tau(h_e^z)=-1$.
\end{enumerate}
\end{claim}

\begin{proof}[Proof of Claim~\ref{cl:balanced-orientation}]
Keep the directions on $G[\bar A]$ and $\delta_G(A)$ as in $Q$.
Consider any extension of $\tau$ to $G^-[A]$ satisfying
$\sum_{e\in E(G^-[A])}\tau(e)=m$ in $\Z_3$. We also denote this
partial orientation of $G$ by $\tau$.

Identify $\bar A$ to a vertex $w$ in $G^+$ and delete the resulting
loops to obtain $H$. Let $\pi$ be the preorientation at $w$ induced
by $\tau$ on $\delta_{G^+}(A)$ (Fig.~\ref{fig:cut-extension}).
Define $\beta$ on $A$ by~\eqref{eq:positive-boundary} and set
$\beta(w)=\partial_H(\pi,1)(w)$. Since
$\pi(h_e^w)=-\tau(h_e^z)$ for $e\in\delta_{G^+}(A)$, we have
$$
 \sum_{x\in V(H)}\beta(x)
 =-2\sum_{e\in E(G^-[A])}\tau(e)-\partial_Q(\tau,1)(z)
 =-2m-m=0 \quad\text{in }\Z_3.
$$

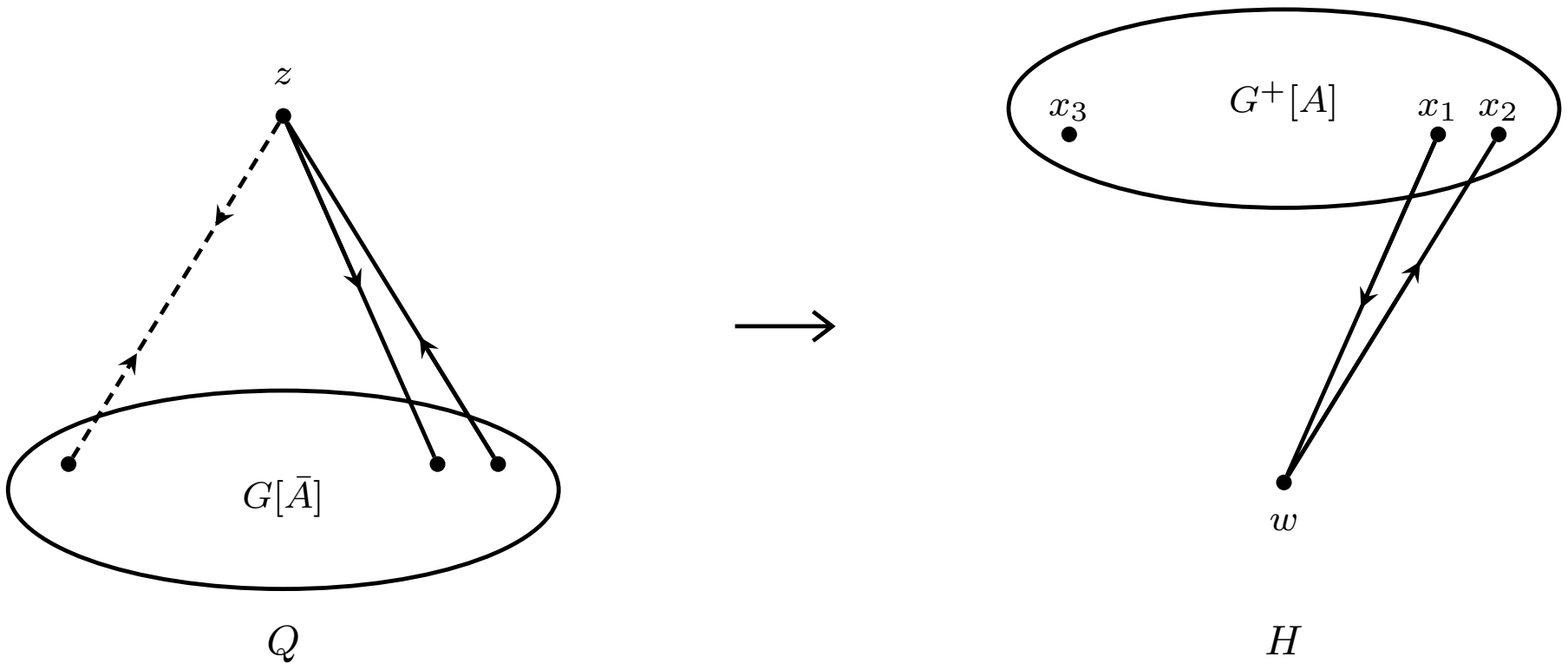
\begin{figure}[htbp]
\centering
\scriptsize
\captionsetup[subfloat]{labelsep=none,format=plain,labelformat=empty}

\begin{minipage}[c]{0.45\textwidth}
\centering
\subfloat[$Q$]{%
\begin{tikzpicture}[
    scale=0.7,
    vertex/.style={
        circle,
        draw,
        fill=black,
        minimum size=3pt,
        inner sep=0pt
    }
]
\path[use as bounding box] (-0.65,0) rectangle (7.25,6.55);

\draw[line width=0.9pt]
    (3.30,1.20) ellipse (3cm and 1.08cm);

\node[vertex] (z)  at (3.30,5.27) {};
\node[vertex] (b1) at (4.98,1.48) {};
\node[vertex] (b2) at (5.64,1.48) {};
\node[vertex] (b3) at (0.96,1.48) {};

% Positive edges
\draw[line width=0.9pt]
    (z) -- coordinate[pos=.50] (m1) (b1)
    (z) -- coordinate[pos=.64] (m2) (b2);

\draw[-stealth,line width=0.9pt] (z)  -- (m1);
\draw[-stealth,line width=0.9pt] (b2) -- (m2);

% Both half-edges leave their incident vertices, so tau(f_3) = 1.
\draw[negative edge,postaction={decorate},decoration={markings,
    mark=at position .31 with {\arrow{stealth}},
    mark=at position .69 with {\arrowreversed{stealth}}}]
    (z) -- (b3);

% Labels
\node at (3.30,5.70) {$z$};
\node at (3.30,1.12) {$G[\bar{A}]$};

\end{tikzpicture}%
}
\end{minipage}%
\begin{tikzpicture}[scale=0.7]
\draw[line width=0.9pt]
    (0,0) -- (1.06,0)
    (0.85,0.16) -- (1.06,0) -- (0.85,-0.16);
\end{tikzpicture}%
\begin{minipage}[c]{0.45\textwidth}
\centering
\subfloat[$H$]{%
\begin{tikzpicture}[
    scale=0.7,
    vertex/.style={
        circle,
        draw,
        fill=black,
        minimum size=3pt,
        inner sep=0pt
    }
]
\path[use as bounding box] (-0.65,0) rectangle (7.25,6.55);

\draw[line width=0.9pt]
    (3.30,5.35) ellipse (3cm and 1.08cm);

\node[vertex] (w)  at (3.30,1.28) {};
\node[vertex] (x1) at (4.98,5.07) {};
\node[vertex] (x2) at (5.64,5.07) {};
\node[vertex] (x3) at (0.96,5.07) {};

% Positive edges with the inherited half-edge directions
\draw[line width=0.9pt]
    (w) -- coordinate[pos=.50] (m1) (x1)
    (w) -- coordinate[pos=.64] (m2) (x2);

\draw[-stealth,line width=0.9pt] (x1) -- (m1);
\draw[-stealth,line width=0.9pt] (w)  -- (m2);

% Labels
\node at (3.30,0.85) {$w$};
\node[above] at (x1) {$x_1$};
\node[above] at (x2) {$x_2$};
\node[above] at (x3) {$x_3$};
\node at (3.30,5.43) {$G^+[A]$};

\end{tikzpicture}%
}
\end{minipage}

\caption{Three edges of $\delta_G(A)$ and their ends $x_1,x_2,x_3$
in $A$. The two positive edges retain their directions at $x_1$ and
$x_2$. The negative edge contributes $-1$ to $\beta(x_3)$.}
\label{fig:cut-extension}
\end{figure}

The preorientation $\pi$ cannot extend in $H$, since its extension
would orient the remaining edges of $G^+[A]$ and give a $\Z_3$-NZF
in $G$. Now $d_H(w)=p\le5$ and $d_H(x)=7-d_{G^-}(x)\ge4$ for
$x\in A$. By~\eqref{eq:proper-A}, $d_H(S)\ge6$ for every
$S\subsetneq A$ with $|S|\ge2$.

For each such choice of directions on $G^-[A]$, let $Y$ be as
in~\eqref{eq:Y} for $H$, $w$ and $\beta$. Lemma~\ref{lem:extension}
gives
\begin{equation}\label{eq:balance}
 |Y|\ge8-p\ge3,\qquad
 |Y|=3\ \Longrightarrow\ d_{G^-}(y)=3\ \text{for every }y\in Y.
\end{equation}

For~\textup{(i)}, set $\tau(e)=1$ for every $e\in E(G^-[A])$.
Both values of $\tau(e)$ occur on the negative edges at each
vertex of $Y$. Thus the edges $e\in\delta_{G^-}(A)$ with
$\tau(e)=-1$ meet at least $|Y|\ge8-p$ distinct vertices of $A$.

For~\textup{(ii)}, suppose that $m\equiv1\pmod3$ and put
$k=|\{e\in\delta_{Q^-}(z):\tau(e)=-1\}|$.
Choose any edge $ab\in E(G^-[A])$. Set $\tau(ab)=1$ and
$\tau(e)=-1$ for every other edge of $G^-[A]$. The sum of these
values is $2-m\equiv m\pmod3$, so~\eqref{eq:balance} still applies.
Each vertex of $Y\setminus\{a,b\}$ is incident with one of the
$q-k$ edges in $\delta_{G^-}(A)$ with value $1$. Hence
$3\le|Y|\le2+q-k$. Together with~\textup{(i)}, this gives
\begin{equation}\label{eq:mixed}
 3\le8-p\le k\le q-1.
\end{equation}
Thus $p+q\ge9$, so $p=5$ and $q\ge4$ by~\eqref{eq:cutbounds}.

Suppose that $q=4$. Then $k=3$. Let $x$ be the end in $A$ of the
unique edge in $\delta_{G^-}(A)$ with value $1$. For each choice of $ab$
above, $Y\subseteq\{a,b,x\}$. By~\eqref{eq:balance}, these three
vertices are distinct and $d_{G^-}(x)=3$. Since $ab$ was arbitrary,
no edge of $G^-[A]$ is incident with $x$. By the proof
of~\textup{(i)}, the three edges in $\delta_{G^-}(A)$ with value
$-1$ have distinct ends in $A$. Hence $d_{G^-}(x)\le2$, a
contradiction.

It follows that $p=q=5$ and $3\le k\le4$. Since $p=q$, switching
at $\bar A$ in both $G$ and $Q$ preserves $|E(G^-)|$ and the
choice of $A$. It also preserves the boundary on $Q$ and the
half-edge values at $z$. The positive edges at $z$ are now
negative, so~\eqref{eq:mixed} gives the same bound for them.
\end{proof}

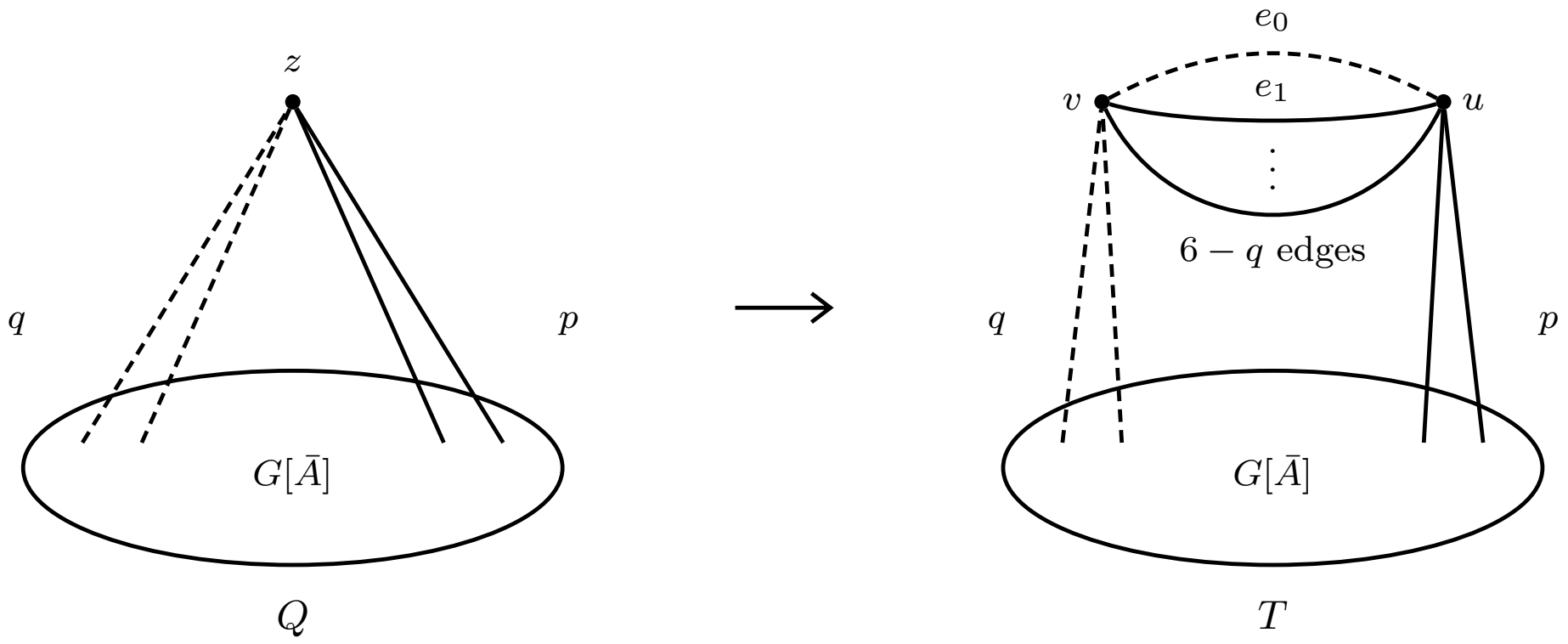
\begin{figure}[H]
\scriptsize
\captionsetup[subfloat]{labelsep=none,format=plain,labelformat=empty}
\centering
\begin{minipage}[c]{0.45\textwidth}
\centering
\subfloat[$Q$]{%
\begin{tikzpicture}[scale=0.7]
\path (-0.65,0) (7.25,6.55);
\draw[line width=0.9pt] (3.30,1.20) ellipse (3cm and 1.08cm);
{
\tikzstyle{every node}=[draw,fill=black, minimum size=3pt,inner sep=0pt,shape=circle]
\path (3.30,5.27) node (z) {};
\draw[negative edge] (0.96,1.48) --  (z);
\draw[negative edge] (1.62,1.48) -- (z);
\draw[line width=0.9pt] (4.98,1.48) -- (z);
\draw[line width=0.9pt] (5.64,1.48) --  (z);
}
\node at (3.30,5.70) {$z$};
\node at (0.23,2.80) {$q$};
\node at (6.37,2.80) {$p$};
\node at (3.30,1.12) {$G[\bar{A}]$};
\end{tikzpicture}%
}
\end{minipage}%
\begin{tikzpicture}[scale=0.7]
\draw[line width=0.9pt] (0,0) -- (1.06,0)
                        (0.85,0.16) -- (1.06,0) -- (0.85,-0.16);
\end{tikzpicture}%
\begin{minipage}[c]{0.45\textwidth}
\centering
\subfloat[$T$]{%
\begin{tikzpicture}[scale=0.7]
\path (-0.65,0) (7.25,6.55);
\draw[line width=0.9pt] (3.30,1.20) ellipse (3cm and 1.08cm);
{
\tikzstyle{every node}=[draw,fill=black, minimum size=3pt,inner sep=0pt,shape=circle]
\path (1.40,5.27) node (v) {};
\path (5.20,5.27) node (u) {};
\draw[negative edge] (0.96,1.48) --  (v);
\draw[negative edge] (1.62,1.48) --  (v);
\draw[line width=0.9pt] (4.98,1.48) --  (u);
\draw[line width=0.9pt] (5.64,1.48) -- (u);
\draw[negative edge] (v) to[bend left=28] (u);
\draw[line width=0.9pt] (v) .. controls (2.32,5.00) and (4.28,5.00) .. (u);
\draw[line width=0.9pt] (v) .. controls (2.20,3.62) and (4.40,3.62) .. (u);
}
\node at (1.07,5.27) {$v$};
\node at (5.53,5.27) {$u$};
\node at (3.30,6.18) {$e_0$};
\node at (3.30,5.39) {$e_1$};
\node at (3.30,4.67) {$\vdots$};
\node at (3.30,3.60) {$6-q$ edges};
\node at (0.23,2.80) {$q$};
\node at (6.37,2.80) {$p$};
\node at (3.30,1.12) {$G[\bar{A}]$};
\end{tikzpicture}%
}
\end{minipage}
\caption{Splitting $z$ into $u$ and $v$ to obtain $T$.}
\label{fig:split}
\end{figure}

Split $z$ into $u$ and $v$, assigning the positive edges to $u$
and the negative edges to $v$. Add one negative edge $e_0$ and
$6-q$ positive edges $e_1,\ldots,e_{6-q}$ between $u$ and $v$
to obtain $T$ (Fig.~\ref{fig:split}). Then $d_T(v)=7$ and
$d_{T-e_1}(v)=6$.

Every edge-cut of $T-e_1$ that does not separate $u$ and $v$ is
an edge-cut of $Q$ and hence has size at least six.
For an edge-cut separating them, write the side containing $v$ as
$X\cup\{v\}$ with $X\subseteq\bar A$. By~\eqref{eq:min-signature},
$2|E_{G^-}(A,X)|\le2d_{G^-}(X)\le d_G(X)$.
Hence
$$
 d_{T-e_1}(X\cup\{v\})=6+d_G(X)-2|E_{G^-}(A,X)|\ge6.
$$
Thus both $T-e_1$ and $T$ are $6$-edge-connected. Since $|A|\ge4$
and $|E(G[A])|=(7|A|-p-q)/2\ge9>7-q$, both are smaller than $G$.

Given a $\Z_3$-NZF $(\tau,1)$ in $T$ or $T-e_1$, delete the
edges joining $u$ and $v$ and identify $u$ and $v$ to obtain $Q$.
The induced orientation has boundary $-2\tau(e_0)=\tau(e_0)$ at
$z$ in $\Z_3$ and zero on $\bar A$.

\begin{claim}\label{cl:cut-size}
$m\equiv1\pmod3$ and $p=q=5$.
\end{claim}

\begin{proof}[Proof of Claim~\ref{cl:cut-size}]
By minimality, $Q$ admits a $\Z_3$-NZF. Since $q\le5$, we may
reverse all directions if necessary so that at most two negative
edges at $z$ have value $-1$.

Apply Lemma~\ref{lem:complete} at $v$ in $T-e_1$ to obtain a
$6$-edge-connected signed graph $K$. Since $K$ contains $G[\bar A]$,
Claim~\ref{cl:negativeB} gives $\epsilon(K)\ge2$. By minimality,
$K$ admits a $\Z_3$-NZF. This induces a $\Z_3$-NZF $(\tau,1)$ in
$T-e_1$ with exactly three half-edges directed toward $v$, one in
each lifted pair. We may assume that $\tau(e_0)=-1$.
In the induced orientation of $Q$, the boundary at $z$ is $-1$
and at most two negative edges at $z$ have value $-1$.

Since $8-p\ge3$, Claim~\ref{cl:balanced-orientation}\textup{(i)}
implies that neither orientation of $Q$ has boundary $m$ at $z$.
Thus $m\equiv1\pmod3$. Reversing the second orientation gives
boundary $1$ at $z$, so $p=q=5$ by
Claim~\ref{cl:balanced-orientation}\textup{(ii)}.
\end{proof}

\medskip
\noindent\textbf{The final step.}
By Claim~\ref{cl:cut-size}, $e_0$ and $e_1$ are the only edges
joining $u$ and $v$ in $T$. Since $T$ contains $G[\bar A]$,
Claim~\ref{cl:negativeB} and minimality give a $\Z_3$-NZF $(\tau,1)$
in $T$ with $\tau(e_0)=1$. The induced orientation of $Q$ has
boundary $1$ at $z$ and zero on $\bar A$.

Let $x$ be the end of $e_1$ with $\tau(h_{e_1}^x)=1$. The five
edges in $E_T(x,\bar A)$ correspond to the five edges of one sign
at $z$ in $Q$. By Claim~\ref{cl:balanced-orientation}\textup{(ii)},
three or four of their half-edges at $x$ are directed toward $x$.
Since $\tau(e_0)=\tau(h_{e_1}^x)=1$, we have
$\partial_T(\tau,1)(x)=\pm1$, a contradiction.\qed

%%%%%%%%%%%%%%%%%%%%%%%%%%%%%%%%%%%%%%%%

\end{document}